\documentclass[11pt]{article}
\usepackage[margin=1in]{geometry}
\usepackage{amsmath,amssymb,amsthm,booktabs,hyperref,xcolor,pgfplots}
\pgfplotsset{compat=1.17}
\newtheorem{theorem}{Theorem}[section]
\newtheorem{lemma}[theorem]{Lemma}

\theoremstyle{remark}
\newtheorem{remark}[theorem]{Remark}
\numberwithin{equation}{section}
\title{Branch and bound with dual certificates for low autocorrelation binary sequences, with the optimal
sequences of lengths 67--71}
\author{Tristan Hearn}
\date{}
\begin{document}
\maketitle

\begin{abstract}
The low autocorrelation binary sequence problem asks for a sequence of $\pm1$ entries of given length whose aperiodic
autocorrelations have the smallest sum of squares. The problem arises in radar pulse compression and in statistical
physics, and it recently has been used as a benchmark for quantum optimization methods. This paper describes an
exhaustive branch and bound method for this problem, in which subtrees are discarded by lower bounds that are valid
for every choice of a vector of multipliers, so that the rules used to choose this vector affect the speed of the search
but not its correctness. The bounds are
combined with congruences for the energy modulo 4 and 8. Over the lengths 52 to 66, with a fixed
implementation on one graphics processing unit (GPU), the computing time required to prove optimality grows as about
$1.53^N$, whereas the number of nodes visited by the previous exhaustive search was reported to grow as
about $1.73^N$. The minimum has been
known for lengths up to 66. We apply the method to determine the minimum for the lengths 67 to 71.
\end{abstract}

\section{Introduction}\label{sec:intro}
Consider a binary sequence $s = [s_0, s_1, \ldots, s_{N-1}]$ with $s_i \in \{-1, 1\}$, and define its aperiodic
autocorrelations and its energy by
\begin{equation}\label{eq:energy}
C_k = \sum_{i=0}^{N-k-1} s_i s_{i+k}, \quad 1 \le k \le N-1, \qquad E(s) = \sum_{k=1}^{N-1} C_k^2 .
\end{equation}
The low autocorrelation binary sequence (LABS) problem is to determine
\[
E_N = \min_{s \in \{-1,1\}^N} E(s),
\]
or, equivalently, the largest merit factor $N^2/(2E)$. For instance, for $N = 4$ the constant sequence
$[1, 1, 1, 1]$ has $C_1 = 3$, $C_2 = 2$, $C_3 = 1$ and energy $E = 9 + 4 + 1 = 14$, whereas $[1, 1, 1, -1]$ has
$C_1 = 1$, $C_2 = 0$, $C_3 = -1$ and $E = 2$. No sequence of length 4 does better: $C_1$ is a sum of three terms
$\pm 1$ and hence odd, and $C_3 = s_0 s_3 = \pm 1$, so $E \ge 2$. Thus $E_4 = 2$ and the best merit factor is $4$. Sequences with small energy are wanted for pulse
compression in radar and sonar, where the off-peak autocorrelations appear as sidelobes, and the problem is the
ground-state problem of the Bernasconi model, a spin glass without disorder; see, e.g., Packebusch and
Mertens~\cite{packebusch2016} for a discussion of both settings.

In the last few years the LABS problem has been used as a test problem for quantum optimization; see, e.g.,
Shaydulin et al.~\cite{shaydulin2024} and Koch et al.~\cite{koch2026}. Montanaro~\cite{montanaro2020} mentions it as
an application of a quantum branch and bound algorithm. Shaydulin et
al.~\cite{shaydulin2024} compare the growth with $N$ of the time required by the quantum approximate optimization
algorithm (QAOA), in noiseless simulation, with the growth of the time required by classical heuristics and by the
branch and bound method of Packebusch and Mertens, and report a more favorable growth for QAOA: about $1.46^N$ at depth $p = 12$, and about $1.21^N$ when QAOA is
combined with quantum minimum finding, against about $1.34^N$ for memetic tabu search, the best classical heuristic considered there,
and about $1.73^N$ for branch and bound. A comparison of this kind is only as informative as the
classical method it is measured against, and the exact frontier, i.e., the largest $N$ for which $E_N$ is known,
had not moved since 2016, when Packebusch and Mertens determined $E_{66}$.

It is the purpose of the present paper to describe a branch and bound method for the LABS problem that makes the
correctness of the computations easy to examine, and to measure how its computing time grows with $N$. The method of
this paper distinguishes itself from earlier exhaustive searches in that the lower bounds used to discard subtrees are
dual certificates that hold for every choice of multiplier vector. Here, a \emph{multiplier vector} assigns a real weight
to each autocorrelation, and a \emph{dual certificate} is a lower bound for the energy of all sequences in a subtree that is
computed from such a vector, and that is valid no matter how the vector was found. We refer to the choice of the rules
that select the multipliers, of the number of iterations, and of the order of the tests as the \emph{tuning} of the
search. The tuning therefore can only make a cut happen sooner or later; it cannot make a cut
invalid, and it lies outside of what has to be trusted. Earlier exhaustive searches bound each autocorrelation separately; we
are not aware of one that couples the autocorrelations at different lags through multipliers, as Theorem~\ref{thm:box}
does.

We first apply the method to lengths for which the minimum is known. On one graphics processing unit (GPU), the
computing time needed to show that $E_N$ is optimal grows as about $1.526^N$ for $N = 52\text{--}66$; see
Section~\ref{sec:scaling} for a comparison with the growth reported by Packebusch and Mertens. We then apply the method to
determine $E_N$ for $N = 67, \ldots, 71$. Each minimum is determined by one exhaustive search, in at most
14.4 hours of GPU time; the searches used one type of GPU, except for a part of the search for $N = 71$. In
every case the minimum equals the best known energy, as has been the case for every exhaustive result to
date~\cite{packebusch2016}. The thresholds of the searches are furnished by congruences for the energy modulo 4 and,
for some of the lengths $N \le 66$, modulo 8; for every $N$ we show that the energy modulo 8 is a function
of the sums of the entries in the even and odd positions.

The rest of the paper is organized as follows. Sections~\ref{sec:arith} and~\ref{sec:bb} present the energy
congruences and the branch and bound method (with longer proofs in Appendix~\ref{sec:formal}).
Sections~\ref{sec:valid} and~\ref{sec:records} report the validation, scaling measurements, and new minima, and
Section~\ref{sec:concl} concludes.

We conclude this section with some comments on related work. Lindner~\cite{lindner1975}
reported an exhaustive computation for lengths up to 40. The later extensions of the exact frontier used variants of the
branch and bound method of Mertens~\cite{mertens1996}: $N = 48$ in 1996~\cite{mertens1996}, $N = 60$ by Bauke and
Mertens in 2004~\cite{bauke2004}, $N = 64$ by Wiggenbrock on 18 GPUs in 2010~\cite{wiggenbrock2010}, and $N = 66$ by
Packebusch and Mertens in 2016~\cite{packebusch2016}, whose search used about a week of wall-clock time on 248 cores
for $N = 64$ and the equivalent of roughly 32 and 55 days for $N = 65$ and $66$.
Prestwich~\cite{prestwich2013} tightened the bounds of~\cite{mertens1996} on the individual autocorrelations by
exploiting cancellations among products with free entries, and lowered the threshold by 4 below the best energy found,
because the energies of the sequences of one length differ by multiples of 4, a fact credited there to Militzer et
al.~\cite{militzer1998}. Clausen et al.~\cite{clausen2024} describe a dynamic programming method for binary polynomial
programs of limited reach, and solve LABS instances in which only the autocorrelations at small lags enter. Cz\'egel~\cite{czegel2026}
describes a quantum-classical branch and bound method and remarks that no optimum beyond $N = 66$ had been proved;
that paper also contains the congruence of Theorem~\ref{thm:mod8} for $N \equiv 2 \pmod 4$, and uses the resulting
step of 8 between energies in its threshold. Lower bounds that are valid for inexact dual solutions are standard in
mixed-integer programming; see, e.g., Neumaier and Shcherbina~\cite{neumaier2004}. Box relaxations with
Fenchel or Frank--Wolfe certificates are used in branch and bound methods for mixed-integer convex
programs~\cite{buchheim2017,hendrych2025}, quadratic convex reformulations of 0-1 polynomial programs, including
LABS, are discussed by Elloumi et al.~\cite{elloumi2021}, and a Lagrangian bound valid for every multiplier vector is
implemented in a general exact solver for binary polynomial problems~\cite{schicker2026}. Exhaustive searches for
other sequences defined by their autocorrelations have been pruned by bounds on the power spectral density and
completed with SAT solvers; see, e.g., Bright et al.~\cite{bright2019golay} for complex Golay pairs.

\section{Arithmetic of the energy}\label{sec:arith}
This section derives congruences for the energy~\eqref{eq:energy}. They serve two purposes in the searches. A
congruence $E \equiv a \pmod{2^e}$ that holds for all sequences of length $N$ shows that the energies below a target
$E^{\rm best}$ are at most
\[
E^\ast = \max\{E < E^{\rm best} : E \equiv a \pmod{2^e}\},
\]
and a search only has to show that no sequence has $E \le E^\ast$. Moreover, a congruence whose residue depends on a
few sums of entries could split the search into classes with different thresholds; the searches of this paper use a
single threshold.

The congruence of Lemma~\ref{lem:pair} below also bounds individual autocorrelations; see Section~\ref{sec:lower}.

We first note that the number of $-1$ entries among the $N$ products that make up $C_k$ and $C_{N-k}$ is even.

\begin{lemma}\label{lem:pair}
For every $s \in \{-1,1\}^N$ and $1 \le k \le N-1$,
\begin{equation}\label{eq:pair}
C_k + C_{N-k} \equiv N \pmod 4 .
\end{equation}
\end{lemma}

\begin{proof}
The sum $C_k + C_{N-k}$ has $(N-k) + k = N$ terms, each of which is $\pm1$. An index $t$ occurs as a factor in the
terms of $C_k$ once if $t < N-k$ and once if $t \ge k$, and in the terms of $C_{N-k}$ once if $t < k$ and once if
$t \ge N-k$. Thus, every $s_t$ occurs exactly twice, and the product of the $N$ terms equals $\prod_t s_t^2 = 1$. It
follows that the number of terms equal to $-1$ is even, and therefore $C_k + C_{N-k} = N - 2\cdot\#\{-1\} \equiv N
\pmod 4$.
\end{proof}

Wiggenbrock~\cite{wiggenbrock2010} used the congruence~\eqref{eq:pair} to bound the autocorrelations in a branch and
bound search; see Packebusch and Mertens~\cite[Section~3.1.3]{packebusch2016}.

Since the square of an integer is congruent to $0$ or $1$ modulo 4 according as the integer is even or odd, the energy
is congruent modulo 4 to the number of odd autocorrelations. Because $C_k \equiv N - k \pmod 2$, this number is
$\lfloor N/2 \rfloor$, and we obtain $E \equiv \lfloor N/2 \rfloor \pmod 4$. At $N = 67$, for instance, the energies below the best known value $241$ are at most $237$. Prestwich~\cite{prestwich2013} used this step of 4 in the same way.

Let $S_0$ and $S_1$ denote the sums of the entries in the even and the odd positions, respectively, and let
$S = S_0 + S_1$.

\begin{theorem}\label{thm:mod8}
For every $s \in \{-1,1\}^N$,
\[
E \equiv \begin{cases} N/2 - N + S_0^2 + S_1^2 \pmod 8, & N \text{ even}, \\ (N-1)/2 + 2 S_0 S_1 \pmod 8, & N
\text{ odd}. \end{cases}
\]
In particular, $E \equiv 3N/2 - 2 \pmod 8$ for $N \equiv 2 \pmod 4$.
\end{theorem}

\begin{proof}
An even integer $C$ satisfies $C^2 \equiv 2C \pmod 8$, and an odd integer satisfies $C^2 \equiv 1 \pmod 8$. Since
$C_k \equiv N - k \pmod 2$, this gives $E$ modulo 8 as the number of odd autocorrelations plus twice the sum of the even ones,
which sit at the lags $k$ with $k \equiv N \pmod 2$. The latter sum follows from the identities
\[
S^2 = N + 2 \sum_{k=1}^{N-1} C_k, \qquad (S_0 - S_1)^2 = N + 2 \sum_{k=1}^{N-1} (-1)^k C_k,
\]
the second of which is the first one applied to the alternated sequence $[(-1)^i s_i]$. Adding or subtracting the
two identities isolates the lags of either parity, and the stated formula follows after some simplification. For
$N \equiv 2 \pmod 4$ the numbers of even and of odd positions are both equal to the odd number $N/2$, so that $S_0$ and
$S_1$ are odd and $S_0^2 \equiv S_1^2 \equiv 1 \pmod 8$. Then $E \equiv 2 - N/2 \pmod 8$, and $2 - N/2 \equiv 3N/2 - 2
\pmod 8$ because $2N - 4$ is divisible by 8.
\end{proof}

\section{Branch and bound}\label{sec:bb}
\subsection{Search tree and symmetry}
A node of the search tree fixes the first and the last $d$ entries of the sequence, and its four children fix one
more entry at each end. When $N$ is odd, a node of depth $(N-1)/2$ has one free entry and two children. A sequence without
free entries is a \emph{leaf}, and its energy is computed exactly. A node is cut when a lower bound on the energy of every completion exceeds the threshold
$E^\ast$ of Section~\ref{sec:arith}, and a leaf with $E \le E^\ast$ would be a sequence below the target. Negation,
reversal, and alternation $s_i \mapsto (-1)^i s_i$ generate a group of order 8 that leaves the energy invariant. The
search discards images under this group by a lexicographic leader rule. Define the \emph{key} of a sequence at depth
$d$ as the vector of its entries at the positions $0, 1, N-2, N-1$, followed by the positions $j, N-1-j$ for
$j = 2, \ldots, d-1$. A node of depth $d$ is kept if no image of it under the group has a lexicographically larger
key at depth $d$. The rule is applied at the root depth and again at depth 2. Filters
applied at two depths must rank nodes in the same order, since otherwise an orbit can be discarded by both; for even
$N$ this requires care, because alternation then changes the sign of exactly one of the entries $s_j$ and $s_{N-1-j}$, so
that different orders of the positions can select different members of an orbit. The order of the positions
above makes the key at depth 2 the leading part of the key at every depth $d \ge 2$.

\begin{theorem}\label{thm:search}
Let $2 \le d$ and $2d \le N$, and let $E^{\rm best}$ be an integer. Assume that every completion of every node of
depth $d$ that is kept at depth $d$ and at depth $2$ has energy at least $E^{\rm best}$. Then $E(s) \ge E^{\rm best}$
for every $s \in \{-1,1\}^N$.
\end{theorem}

\begin{proof}
Let $s \in \{-1,1\}^N$, and let $s'$ be an image of $s$ under the group whose key at depth $d$ is lexicographically
largest among the eight images. The images of $s'$ are the images of $s$, so the node of depth $d$ that agrees with
$s'$ is kept at depth $d$. It also is kept at depth 2: the key at depth 2 consists of the first four entries of the
key at depth $d$, and an image with a larger key at depth 2 would have a larger key at depth $d$. Since $s'$ is a
completion of this node, the hypothesis gives $E(s') \ge E^{\rm best}$, and the theorem follows from $E(s) = E(s')$.
\end{proof}

The hypothesis of Theorem~\ref{thm:search} is what a search has to supply: a kept node satisfies it when one of the
lower bounds of Section~\ref{sec:lower} exceeds $E^\ast$, or when all of its children
satisfy it.

\subsection{Lower bounds}\label{sec:lower}
Consider a node with free entries $y \in \{-1,1\}^F$. Each autocorrelation can be written as
\[
C_k = c_k + a_k^T y + q_k(y), \qquad |q_k(y)| \le Q_k,
\]
where the superscript $^T$ denotes transposition, $c_k$ collects the products of fixed entries, $a_k^T y$ the
products of a fixed and a free entry, and $q_k$ the products of two free entries. Let $f_k$ denote
the number of products in $C_k$ with at least one free factor, and let $\langle r \rangle$ denote the distance from the
integer $r$ to the nearest multiple of 4. For a node of depth $d$ we use the numbers
\begin{equation}\label{eq:bk}
b_k = \begin{cases} \max\{|c_k| - f_k,\; (N-k) \bmod 2,\; \langle N - c_{N-k} \rangle\}, & 1 \le k \le d, \\
\max\{|c_k| - f_k,\; (N-k) \bmod 2\}, & d < k \le N - 1, \end{cases}
\end{equation}
which form the combined bound of Packebusch and Mertens~\cite[Section~3.1.4]{packebusch2016}. They satisfy
$|C_k| \ge b_k \ge 0$ for every completion. Indeed, $|C_k - c_k| \le f_k$ and $C_k \equiv N - k \pmod 2$; moreover, for
$k \le d$ every product in $C_{N-k}$ has two fixed factors, so that $C_{N-k} = c_{N-k}$, and~\eqref{eq:pair} gives
$C_k \equiv N - c_{N-k} \pmod 4$. A node is cut without further computation when $\sum_k b_k^2 > E^\ast$. Introduce the function
\[
\varphi_k(x) = \max\{|x| - Q_k,\, b_k\}^2
\]
and let $\varphi_k^\ast(\lambda) = \sup_x \{\lambda x - \varphi_k(x)\}$ denote its convex conjugate. A short
computation gives
\[
\varphi_k^\ast(\lambda) = \begin{cases} |\lambda|\,(Q_k + b_k) - b_k^2, & |\lambda| \le 2 b_k, \\
|\lambda|\, Q_k + \lambda^2/4, & |\lambda| > 2 b_k. \end{cases}
\]
Let $A$ denote the matrix with rows $a_k^T$.

\begin{theorem}\label{thm:box}
Every completion of the node satisfies
\begin{equation}\label{eq:box}
E \ge \sum_{k=1}^{N-1} \bigl(\lambda_k c_k - \varphi_k^\ast(\lambda_k)\bigr) - \sum_{j=1}^F \bigl|(A^T \lambda)_j\bigr|
\end{equation}
for every vector $\lambda = [\lambda_k]$ with real entries.
\end{theorem}

\begin{proof}
Let $x_k = c_k + a_k^T y$. Since $|q_k(y)| \le Q_k$, we have $|C_k| \ge |x_k| - Q_k$, and together with
$|C_k| \ge b_k \ge 0$ this gives
\[
C_k^2 \ge \varphi_k(x_k).
\]
By the definition of the conjugate, $\varphi_k(x_k) \ge \lambda_k x_k - \varphi_k^\ast(\lambda_k)$ for every real
$\lambda_k$; this is the Fenchel--Young inequality. Summing over $k$ yields
\[
E \ge \sum_k \bigl(\lambda_k c_k - \varphi_k^\ast(\lambda_k)\bigr) + \lambda^T A y,
\]
and the theorem follows from $\lambda^T A y = \sum_j (A^T \lambda)_j\, y_j \ge -\sum_j |(A^T \lambda)_j|$, where we have
used that $|y_j| = 1$.
\end{proof}

We will refer to the right-hand side of~\eqref{eq:box} as the \emph{box certificate}: since
$-\sum_j |(A^T\lambda)_j|$ is the minimum of $\lambda^T A y$ over the box $[-1,1]^F$, the certificate is a dual bound
for the problem in which the free entries are relaxed to this box. Note that the proof uses no
property of $\lambda$.

We turn to a second certificate, which takes the residues of the autocorrelations modulo 4 into account. Let the node fix the first and the last
$m$ entries, so that the free entries are $s_m, \ldots, s_{N-m-1}$, and assume that $F = N - 2m \ge 2$. Then
$Q_k = \max\{F - k, 0\}$, and $C_k = c_k$ for $k \ge N - m$. Let $H = \lfloor F/2 \rfloor$, let $z_i = (1 - s_i)/2$, and
introduce the sums
\[
T_j = \sum_{i=0}^{j-1} (z_i + z_{N-1-i}), \qquad 0 \le j \le N.
\]

\begin{lemma}\label{lem:chain}
For every $s \in \{-1,1\}^N$ and $1 \le k \le N-1$,
\begin{equation}\label{eq:chain}
C_k \equiv N - k - 2T_k \pmod 4, \qquad T_k \equiv T_{N-k} \pmod 2 .
\end{equation}
\end{lemma}

Thus, the residue of $C_k$ modulo 4 is determined by the parity of $T_k$, and the lags $k$ and $N-k$ share this
parity. Let $p_t \in \{0, 1\}$ denote the parity of $T_{m+t}$ for $0 \le t \le H$. The parity $p_0$ is determined by
the fixed entries, and
\begin{equation}\label{eq:parity}
p_{t+1} = p_t \oplus d_t, \qquad d_t = \begin{cases} 0, & s_{m+t} = s_{N-1-m-t}, \\ 1, & \text{otherwise}, \end{cases}
\end{equation}
where $\oplus$ denotes addition modulo 2. Hence, a choice of $d = [d_0, \ldots, d_{H-1}]$ fixes the residue modulo 4
of every autocorrelation. The same holds for the products of two free entries: $q_v$, $1 \le v \le F-1$, is the
autocorrelation at lag $v$ of the sequence of free entries, and Lemma~\ref{lem:chain} applies to this sequence.
 
Assume that the bounds $b_k$ are integers, and let $\psi$ be a function with
\begin{equation}\label{eq:psi}
\psi(\lambda, r, b) \ge \lambda C - C^2 \quad \text{for all integers } C \equiv r \!\!\pmod 4 \text{ with } |C| \ge b ;
\end{equation}
the maximum of the right-hand side over these $C$ is the best choice. Let $g = A^T \lambda$, with the entries of $g$
indexed by the positions $m, \ldots, N-m-1$ of the free entries, and let
$w_t(d) = -\bigl|g_{m+t} + (-1)^d g_{N-1-m-t}\bigr|$ for $0 \le t \le H-1$ and $d \in \{0, 1\}$. We define the
\emph{trellis certificate} by
\begin{equation}\label{eq:trellis}
\begin{split}
\tau(\lambda) = {} & \sum_{k=1}^{N-1} \bigl(\lambda_k c_k - |\lambda_k|\, Q_k\bigr) - \sum_{k=1}^{m} \bigl(\psi(\lambda_k,
N - c_{N-k}, b_k) + \psi(\lambda_{N-k}, c_{N-k}, b_{N-k})\bigr) \\
& - \epsilon\, |g_{m+H}| + \min_{d \in \{0,1\}^H} \sum_{t=0}^{H-1} \bigl(w_t(d_t) + \sigma_t(p_{t+1})\bigr),
\end{split}
\end{equation}
where $\epsilon = 1$ if $F$ is odd and $\epsilon = 0$ otherwise, the parities $p_{t+1}$ are given
by~\eqref{eq:parity}, and $\sigma_t(p)$ is the contribution of the lags whose residues are fixed by the parity
$p_{t+1} = p$; its explicit formula is given in Appendix~\ref{sec:formal}. The minimum
in~\eqref{eq:trellis} is a shortest path problem on a two-state layered graph (a trellis) with states
$p_{t+1} \in \{0, 1\}$ per pair of free entries, and it is evaluated in $O(H)$ operations by a Viterbi-type
recursion~\cite{forney1973}; see Appendix~\ref{sec:formal}.

\begin{theorem}\label{thm:trellis}
Every completion of the node satisfies $E \ge \tau(\lambda)$ for every vector $\lambda = [\lambda_k]$ with real
entries.
\end{theorem}

Lemma~\ref{lem:chain} and Theorem~\ref{thm:trellis} are shown in Appendix~\ref{sec:formal}.

Both certificates are valid for every $\lambda$. They are evaluated at depths $d \ge 18$ with $F \le 32$. The search
chooses $\lambda$ by projected-gradient steps with Barzilai--Borwein step sizes~\cite{barzilai1988}, which move a point
$y \in [-1,1]^F$ so as to reduce $\sum_k \varphi_k(x_k)$, where $x_k = c_k + a_k^T y$, starting from the point obtained at the
parent node; the multipliers are the derivatives $\lambda_k = \varphi_k'(x_k)$. At most eight steps are taken at
$N = 67$ and $68$, and at most ten in the other searches. The box certificate is evaluated first for multipliers taken
from the parent node, and then after each step. The trellis certificate is evaluated for a weighted mean of the
multipliers of the steps, which is rounded and, except at $N = 67$, multiplied by $0.8$. At $N = 70$ and $71$, and
in the searches of Section~\ref{sec:scaling}, a table decides when to run the trellis certificate. Its entries depend, among other quantities, on the depth and on the
gap, i.e., the amount by which the largest value of the box certificate found so far at the node falls short of
$E^\ast$. These choices constitute the tuning of the search, and none of them affects correctness: a poor choice
of $\lambda$ gives a weaker bound and a later cut, but never an invalid one. Thus, the search can be tuned without new proofs.

\subsection{Floating-point evaluation}\label{sec:rounding}
The kernel stores the multipliers as $\lambda_k = \sigma G_k$, where the $G_k$ are integers with $|G_k| \le 127$ and
$\sigma > 0$ is a single-precision number. Let $K$ be a set of lags with $\sigma |G_k| \le 2 b_k$ for $k \in K$, and
define the integers
\begin{align*}
I_1 &= \sum_{k=1}^{N-1} \bigl(G_k c_k - |G_k|\, Q_k\bigr) - \sum_{k \in K} |G_k|\, b_k - \sum_{j=1}^F \bigl|(A^T G)_j\bigr|, \\
I_2 &= \sum_{k \notin K} G_k^2, \qquad I_3 = \sum_{k \in K} b_k^2 .
\end{align*}
Since $\bigl(|\lambda|/2 - b_k\bigr)^2 \ge 0$, we have $\varphi_k^\ast(\lambda) \le |\lambda|\, Q_k + \lambda^2/4$ for
every $\lambda$, and it follows from Theorem~\ref{thm:box} that
\begin{equation}\label{eq:kernel}
E \ge \sigma I_1 - \tfrac14 \sigma^2 I_2 + I_3 .
\end{equation}
The same argument applies to the multipliers $t\lambda$ with $0 \le t \le 1$, i.e., $\sigma$ may be replaced by $t\sigma$
in~\eqref{eq:kernel}. The right-hand side then is a concave quadratic function of $t$ with its maximum at
$t = 2 I_1/(\sigma I_2)$. When $0 < 2 I_1 \le \sigma I_2$, this value lies in $(0, 1]$, and we obtain
\begin{equation}\label{eq:rescaled}
E \ge I_3 + I_1^2/I_2 .
\end{equation}
The kernel evaluates~\eqref{eq:kernel} and, except at $N = 67$, also~\eqref{eq:rescaled}. It lets $k \in K$ only when
$\sigma|G_k|$ is smaller than $2 b_k$ by a relative margin of $10^{-5}$, so that rounding errors in this comparison are
harmless. Similarly, an error in the condition for~\eqref{eq:rescaled} changes $t$ only by a relative amount far below
this margin. The integers are computed exactly. A node is cut when the computed value of the right-hand side of~\eqref{eq:kernel}
or~\eqref{eq:rescaled} is at least the computed value of
\begin{equation}\label{eq:margin}
E^\ast + 1.001 + 10^{-5}\,\Sigma,
\end{equation}
where $\Sigma$ denotes the sum of the absolute values of the terms on that right-hand side.

\begin{lemma}\label{lem:round}
Let $N \le 71$ and $0 \le E^\ast \le 1000$, and let the operations be carried out in IEEE single-precision arithmetic
with rounding to nearest, except that the quotient in~\eqref{eq:rescaled} may have an error of two units in the last
place. If a node is cut by~\eqref{eq:kernel} or~\eqref{eq:rescaled}, then every completion of the node has energy larger
than $E^\ast$.
\end{lemma}

\begin{proof}
The number of products in $C_k$ is $N - k$. Hence $|c_k| + Q_k + \sum_j |(a_k)_j| \le N - k$ and $b_k \le N - k$, which
gives $|I_1| \le 2 \cdot 127 \sum_k (N - k) = 127\, N(N-1) < 2^{24}$. Similarly, $I_2 \le 127^2 (N-1) < 2^{24}$ and
$I_3 \le \sum_k (N-k)^2 < 2^{24}$. The three integers therefore are converted exactly. Let $u = 2^{-24}$ denote the
unit roundoff. In~\eqref{eq:kernel} there is one rounding in $\sigma I_1$, there are two in $\sigma^2 I_2/4$, and two in
the additions. In~\eqref{eq:rescaled} the square and the addition contribute one rounding each, and the quotient has a
relative error of at most $4u$. In both cases the computed value differs from the exact one by at most
$8u\Sigma$. The computed value of~\eqref{eq:margin} is at least $(1 - 8u)$ times its exact value. It follows that the
exact right-hand side of~\eqref{eq:kernel} or~\eqref{eq:rescaled} is at least
\[
(1 - 8u)\bigl(E^\ast + 1.001 + 10^{-5}\,\Sigma\bigr) - 8u\Sigma > E^\ast,
\]
because $8u < 5 \cdot 10^{-7}$ and $E^\ast \le 1000$. A possible underflow changes the computed value by much less than
the constant $1$ in~\eqref{eq:margin}, and the contraction of a product and a sum into one operation only removes a rounding.
\end{proof}

At $N = 67$ the multipliers taken from the parent node were tested in double-precision arithmetic with the margin $0.001$
instead of~\eqref{eq:margin}. There $\Sigma < 10^{6}$, so that the rounding errors are smaller than $10^{-8}$.

The trellis certificate~\eqref{eq:trellis} is evaluated in single precision for $\lambda_k = \sigma G_k$, where $\sigma$ is a
power of two. All numbers that enter are then integer multiples of $\min\{\sigma, 1\}$, and the kernel cuts only when
the computed value is at least $E^\ast + 0.001$ and the sum of the absolute values of these numbers is below
$2^{23} \min\{\sigma, 1\}$. Its additions and minima therefore are exact.

\begin{remark}\label{rem:sdp}
A bound that is stronger than~\eqref{eq:box} pays only through the subtrees it removes, and strong bounds tend to cut
nodes whose subtrees are small anyway. For instance, a semidefinite relaxation of the node problem, certified by a
Cholesky factorization of a low-rank Burer--Monteiro iterate~\cite{burer2003}, cut 30\% and 45\% of the nodes that the box
certificate left at depths 18 and 19 in a sample at $N = 67$, but the subtrees below these nodes were about 9 and 5 times smaller than average. At
depths 21 and 23 it cut 75\% and 96\%, but there the subtrees that the box certificate leaves have fewer than 9 nodes on average. One iteration cost as much as 7--18 steps of the box certificate (moving its matrix products onto the
GPU's tensor cores reduced the per-iteration cost by only about 12\%). Several cheaper refinements, such as capping
each conjugate by the budget the other lags leave, also were valid but did not reduce the computing time.
\end{remark}

The subtrees below the nodes kept at the root depth are independent. The search lists these nodes in a fixed order and
divides the list into consecutive blocks (\emph{chunks}; at $N = 67$, the 523{,}632 nodes of depth 11
that are kept and have $\sum_k b_k^2 \le E^\ast$ form 27 chunks of at most 20{,}000 nodes), recording progress after each chunk and verifying the node list by a hash on resume.
A search therefore can be split across sessions or across different GPUs, as in the $N = 71$ search of
Section~\ref{sec:records}. Because the kernel evaluates the certificates node by node with data-dependent branches on
the GPU's general-purpose arithmetic units rather than its tensor cores, it scales across GPU generations only with
multiprocessor count and integer throughput.

\section{Computations for lengths with known minima}\label{sec:valid}
The search kernels are written in CUDA
C++, and they are compiled at run time and launched from Python with the CuPy library~\cite{okuta2017}. We first discuss the reliability of the computations and then turn to the growth of the
computing time with $N$.

\subsection{Reliability of the computations}\label{sec:reliability}
The correctness of the results rests on the mathematics of Sections~\ref{sec:arith} and~\ref{sec:bb} and
Appendix~\ref{sec:formal}, and on two properties of the code: that its symmetry filter keeps
exactly the nodes of the
symmetry reduction, and that the compiled kernel carries out the integer and floating-point operations of
Sections~\ref{sec:lower} and~\ref{sec:rounding}. Lemma~\ref{lem:round} bounds the rounding errors of the cuts, but the
kernel itself has not been verified.

We performed a number of checks that support these two properties. The optimal leaves of every configuration of the code
agree with those of a plain search for the nine lengths $N = 20, 23, \ldots, 44$, which cover all residues of $N$
modulo 4. Three of the 27 chunks at $N = 67$ were searched again on a second GPU without the trellis certificate, again without finding
a sequence below the threshold.
Moreover, every search of Section~\ref{sec:scaling} returns the known minimum, and part of one search at a new
length was repeated on a second GPU; see Section~\ref{sec:records}.

\subsection{Growth with the sequence length}\label{sec:scaling}
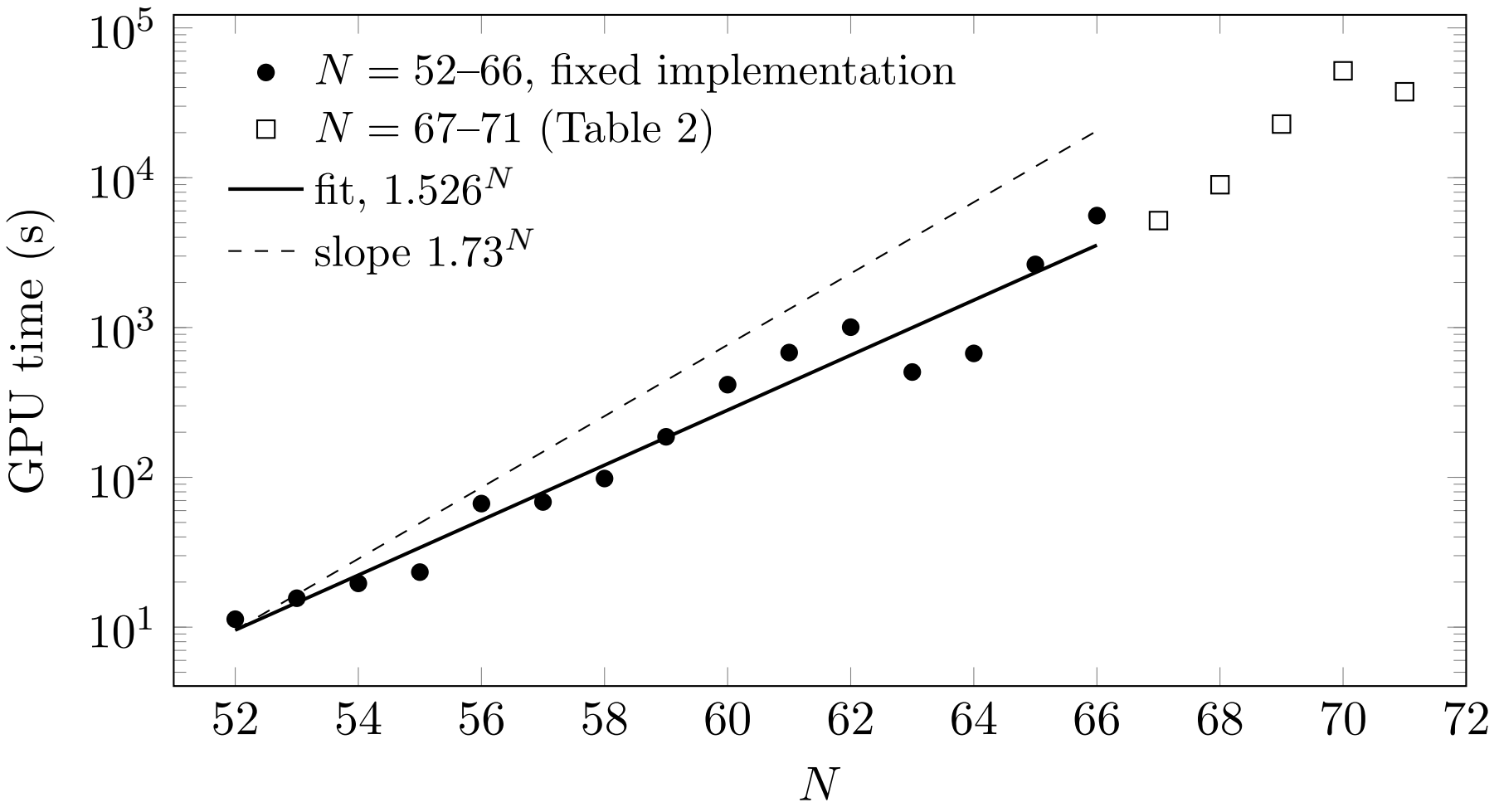
\begin{figure}[t]\centering
\begin{tikzpicture}
\begin{semilogyaxis}[width=0.72\textwidth, height=0.42\textwidth, xlabel={$N$}, ylabel={GPU time (s)}, xmin=51, xmax=72,
  legend pos=north west, legend cell align=left, legend style={font=\small, draw=none, fill=none}]
\addplot[only marks, mark=*, mark size=1.8pt] coordinates {(52,11.3) (53,15.6) (54,19.6) (55,23.3) (56,66.8) (57,68.5) (58,98.2) (59,186.5) (60,415.6) (61,680.5) (62,1005.4) (63,504.5) (64,671.9) (65,2637.9) (66,5586.4)};
\addlegendentry{$N = 52\text{--}66$, fixed implementation}
\addplot[only marks, mark=square, mark size=2pt] coordinates {(67,5175) (68,8978) (69,22801) (70,51707) (71,37486)};
\addlegendentry{$N = 67\text{--}71$ (Table~\ref{tab:records})}
\addplot[domain=52:66, samples=2, thick] {9.554*exp((x-52)*ln(1.526))};
\addlegendentry{fit, $1.526^N$}
\addplot[domain=52:66, samples=2, dashed] {9.554*exp((x-52)*ln(1.73))};
\addlegendentry{slope $1.73^N$}
\end{semilogyaxis}
\end{tikzpicture}
\caption{GPU time of the exhaustive searches. The fit uses the lengths $N = 52\text{--}66$ only; the searches at
$N = 67\text{--}71$ used other versions of the kernel, and part of the search at $N = 71$ used another GPU. The dashed line shows only a slope: it is drawn
through the fitted value at $N = 52$, and is not a time of an earlier search.}\label{fig:scaling}
\end{figure}

A comparison with the computing times of Packebusch and Mertens~\cite{packebusch2016}, who extrapolated about 12{,}600
single-CPU days for $N = 66$, mixes a change of hardware with a change of method. We therefore compare the growth of
the computing time with $N$ for a fixed code and GPU. We measure the growth by searching each length $N = 40\text{--}66$ with a fixed implementation
on one dedicated GPU (NVIDIA RTX PRO 6000 Blackwell Server Edition). The \emph{GPU time} is the time spent in the search kernel, and the numbers of nodes
count the nodes below depth 15; the expansion of the tree to depth 15 is carried out on the processor and is not
included in either. Each search uses the threshold
$E^\ast$ of Section~\ref{sec:arith}, i.e., the largest admissible value below the known minimum, so that it shows the minimum to be
optimal, and every residue of $N$ modulo 4 is represented. No search
found a sequence below its threshold, and the 27 searches took 3.3 hours of GPU time in all,
and 6.0 hours of elapsed time. The difference matters for the short searches: the elapsed time was
572 seconds at $N = 52$, but only 1\% longer than the GPU time at $N = 66$.
Table~\ref{tab:scaling} reports the results for the fitted range $N = 52\text{--}66$, and Figure~\ref{fig:scaling} shows the GPU times.

\begin{table}[h]\centering\small
\begin{tabular}{@{}rrrrrrr@{}}\toprule
$N$ & $E_N$ & $E^\ast$ & nodes & GPU time (s) & ns/node & time to find (s) \\ \midrule
52 & 166 & 162 & $1.78\cdot10^{9}$ & 11.3 & 6.3 & 6.5 \\
53 & 170 & 166 & $2.27\cdot10^{9}$ & 15.6 & 6.9 & 6.0 \\
54 & 175 & 167 & $2.71\cdot10^{9}$ & 19.6 & 7.2 & 13.2 \\
55 & 171 & 167 & $3.18\cdot10^{9}$ & 23.3 & 7.3 & 8.9 \\
56 & 192 & 188 & $8.64\cdot10^{9}$ & 66.8 & 7.7 & 37.1 \\
57 & 188 & 184 & $8.82\cdot10^{9}$ & 68.5 & 7.8 & 38.9 \\
58 & 197 & 189 & $1.27\cdot10^{10}$ & 98.2 & 7.7 & 66.8 \\
59 & 205 & 201 & $2.52\cdot10^{10}$ & 186.5 & 7.4 & 74.4 \\
60 & 218 & 214 & $5.10\cdot10^{10}$ & 415.6 & 8.2 & 164.4 \\
61 & 226 & 222 & $8.34\cdot10^{10}$ & 680.5 & 8.2 & 409.0 \\
62 & 235 & 227 & $1.22\cdot10^{11}$ & 1005.4 & 8.2 & 463.8 \\
63 & 207 & 203 & $5.89\cdot10^{10}$ & 504.5 & 8.6 & 306.3 \\
64 & 208 & 204 & $7.65\cdot10^{10}$ & 671.9 & 8.8 & 412.6 \\
65 & 240 & 236 & $3.19\cdot10^{11}$ & 2637.9 & 8.3 & 1603.0 \\
66 & 257 & 249 & $6.29\cdot10^{11}$ & 5586.4 & 8.9 & 3798.7 \\
\bottomrule\end{tabular}
\caption{Searches on one GPU with a fixed implementation for $N = 52\text{--}66$. The last column is the expected time to find an optimal
sequence (see the end of this section).}\label{tab:scaling}
\end{table}

For $N < 52$ each search takes less than 6 seconds of GPU time, the subtrees below the nodes of depth 15 have on
average fewer than 20 nodes, and the throughput, about $2.4\cdot10^{8}$ nodes per second, is about twice the
value $1.3\cdot10^{8}$ attained at the larger lengths; at $N = 66$ the subtrees have about 5{,}000 nodes on
average. The cost of these short searches is dominated by small subtrees, and they do not reflect the growth at larger $N$. We therefore fit only the lengths $N = 52\text{--}66$. A least-squares fit of the logarithm of the
computing time against $N$ over this range gives a growth of $1.526^N$ (standard error
$0.038$), and the number of nodes grows as $1.497^N$ (standard error
$0.038$). Fits over the two halves of the range give $1.49^N$ for $N = 52\text{--}59$
(standard error $0.05$) and $1.47^N$ for $N = 59\text{--}66$ (standard error $0.13$); these errors are too large to
show whether the rate changes with $N$. However, the ratio of the node counts of successive lengths varies between $0.48$ (at $N = 63$) and
$4.17$ (at $N = 65$), and it follows the minimum energy rather than $N$: at $N = 63$ the minimum
$E_N = 207$ lies below the minimum $235$ at the previous length, so the threshold cuts
off more of the tree. Thus, a single step says little about the growth, which has to be
estimated over a range of lengths.

For comparison, Packebusch and Mertens~\cite{packebusch2016} report that the number of nodes visited by their method grows
as about $1.73^N$, and its computing time as $N \cdot 1.73^N$. Their search determines all optimal sequences, with the
best known energy as a fixed reference. The searches with the threshold $E_N$ described below come closest to this task: over
$N = 52\text{--}66$ their GPU time grows as $1.536^N$ (standard error $0.039$) and their number of nodes as
$1.500^N$ (standard error $0.039$). The bases $1.73$ and $1.536$ differ by a factor of about
3.3 every ten lengths, or between 2.0 and 5.6 when two standard errors are allowed
for. The two rates were fitted over different ranges of $N$. Note that Shaydulin et
al.~\cite{shaydulin2024} report growth rates of two kinds: those for QAOA and for memetic tabu search are for the time needed
to \emph{find} an optimal sequence, and that for branch and bound is for the time needed to prove optimality. Only the
latter should be compared with the times of Table~\ref{tab:scaling} for the proof.

We therefore also measured the time needed to find an optimal sequence with the same method. Each search for
$N = 52\text{--}66$ was repeated on the same GPU with the threshold raised to $E_N$, so that sequences attaining the
minimum are reported, and every one of the at most 27 chunks was timed separately (4.2 hours
of GPU time in all). Every search returned the known minimum. From the times of the chunks we compute the expected time
until the first optimal sequence is reported when the chunks are searched in a uniformly random order; this is the last
column of Table~\ref{tab:scaling}, and it exceeds the exact expectation by at most the time of one chunk, since the chunk that holds
the sequence is counted in full. The expected time to find is between 0.38 and 0.68 of the
time needed for the proof, and it grows as $1.549^N$ (standard error $0.040$), i.e., at the same rate
as the proof to within the error. Thus, for an exhaustive search of this kind finding a minimum is cheaper than proving
it by a factor of about two only, as is to be expected when few chunks contain an optimal sequence, and the heuristic methods compared in~\cite{shaydulin2024}, which give no
proof, remain the methods of choice when only a sequence is wanted.

\section{Minima at new lengths}\label{sec:records}
We turn to lengths for which the minimum has not been known. The searches were carried out on an NVIDIA RTX PRO 6000 and, for part of $N = 71$, an A100.
Table~\ref{tab:records} lists the searches.

\begin{table}[h]\centering\small
\begin{tabular}{@{}rrrrrl@{}}\toprule
$N$ & $E^{\rm best}$ & $E^\ast$ & nodes & GPU time (h) & GPU \\ \midrule
67 & 241 & 237 & $5.97\cdot10^{11}$ & 1.44 & RTX PRO 6000 \\
68 & 250 & 246 & $9.88\cdot10^{11}$ & 2.49 & RTX PRO 6000 \\
69 & 274 & 270 & $2.57\cdot10^{12}$ & 6.33 & RTX PRO 6000 \\
70 & 295 & 291 & $6.00\cdot10^{12}$ & 14.36 & RTX PRO 6000 \\
71 & 275 & 271 & $3.86\cdot10^{12}$ & 10.41 & RTX PRO 6000 + A100 \\
\bottomrule\end{tabular}
\caption{Exhaustive searches at new lengths; none of them found a sequence with $E \le E^\ast$. Nodes and GPU time are
counted as in Table~\ref{tab:scaling}.}\label{tab:records}
\end{table}

\begin{table}[h]\centering\small
\begin{tabular}{@{}rrrl@{}}\toprule
$N$ & $E_N$ & merit factor & run lengths \\ \midrule
67 & 241 & 9.31 & \texttt{B412323441121121221231121111111111} \\
68 & 250 & 9.25 & \texttt{A114112111112212321221113113422331} \\
69 & 274 & 8.69 & \texttt{B114112111112212321221113113422331} \\
70 & 295 & 8.31 & \texttt{24124412417222211111311231121123112} \\
71 & 275 & 9.17 & \texttt{241244124172222111113112311211231121} \\
\bottomrule\end{tabular}
\caption{A sequence of minimum energy for each new length, with its merit factor.}\label{tab:optimal}
\end{table}

In Table~\ref{tab:records}, $E^{\rm best}$ is the best known energy~\cite{knauer2004}, which the search therefore
shows to be the minimum, and $E^\ast$ is the threshold of Section~\ref{sec:arith}, except at $N = 70$. That search
used the threshold $291$ given by the congruence modulo 4 instead of the value $287$ given by Theorem~\ref{thm:mod8};
since no energy congruent to $7$ modulo $8$ lies between $288$ and $294$, the conclusion is the same. Table~\ref{tab:optimal} gives a sequence of minimum energy for each length, in run-length notation: the sequence starts with a run of $+1$ entries, the runs alternate in
sign, and the digits are the run lengths, written in hexadecimal. The sequences are those of
Knauer's list~\cite{knauer2004}, and each energy was recomputed from the sequence. The listed sequences at $N = 69$ and $N = 71$ extend those at $N = 68$
and $N = 70$ by one entry, at the start and at the end, respectively. As described in Section~\ref{sec:lower}, a search
can be divided into parts; the $N = 68$ search, for instance, ran in two parts, and its first part was searched again on a second GPU with
identical totals. The search code is available at \url{https://github.com/thearn/binary-autocorrelation}, together with a notebook
that runs the search for a given length. This is the code of Section~\ref{sec:scaling}; the searches of
Table~\ref{tab:records} used earlier versions of the same kernel, which differ in the ways described in
Sections~\ref{sec:lower} and~\ref{sec:rounding}.

\section{Concluding remarks}\label{sec:concl}
This paper describes a branch and bound method for the LABS problem in which every cut is justified by a proven lower
bound, and in which the bounds that depend on multipliers, i.e., the dual certificates, hold for every choice of these
multipliers. This keeps the trusted part of the computation small while leaving the
search free to be tuned for speed. The GPU time required to prove optimality grows as about $1.53^N$ over the
lengths 52 to 66, and the method determines the minimum energy of binary sequences of lengths $67$ to
$71$ in at most 14.4 hours of GPU time each. It would be interesting to replace the remaining trust in the GPU kernel by an independent
checker of the certificates, as has been done with proof certificates for SAT searches~\cite{bright2021lam}; at
$N = 67$ a stored log of every cut would hold about 40~TB, so such a checker would need to verify certificates as the
search emits them.

\appendix
\section{Proofs}\label{sec:formal}
The results of Sections~\ref{sec:arith} and~\ref{sec:bb}, i.e., the congruences, the lower
bounds, the symmetry reduction, and the argument that turns these into the statement ``no sequence of length $N$ has
energy below the target'', have been verified with the Lean~4 proof assistant and its library Mathlib~\cite{mathlib2020}, using only the standard axioms, in
the development that is entry PALOMAR-2026-12-20-000063, version~1, of the Palomar registry of formalized
mathematics~\cite{palomar-bac}. The registry checks the formal statements of the results of
Section~\ref{sec:arith} and of Theorem~\ref{thm:box} against their proofs.
Theorem~\ref{thm:search}, Lemma~\ref{lem:chain} and Theorem~\ref{thm:trellis} are proved in the same development,
but they are not among the statements that the registry checks. The bounds~\eqref{eq:kernel} and~\eqref{eq:rescaled},
Lemma~\ref{lem:round}, and, for odd $N$, the last step from a node with one free entry to its two children have been
verified in the same way in a later addition to the development, which is not part of the registry entry. There, the
rounding errors are described by the standard model of floating-point arithmetic, i.e., each operation has a bounded
relative error, and underflow and overflow are not considered. The double-precision test at $N = 67$ and the exactness of
the additions in the trellis certificate, both discussed in Section~\ref{sec:rounding}, have not been formalized, and
neither has the GPU kernel. We are not aware of a previous exhaustive search
for LABS whose pruning bounds have been verified formally. This appendix gives the deferred proofs of Lemma~\ref{lem:chain}
and Theorem~\ref{thm:trellis} in conventional form.

\begin{proof}[Proof of Lemma~\ref{lem:chain}]
Substituting $s_i = 1 - 2z_i$ into~\eqref{eq:energy} gives
\[
C_k = (N - k) - 2L_k + 4\sum_{i=0}^{N-k-1} z_i z_{i+k}, \qquad L_k = \sum_{i=0}^{N-k-1} (z_i + z_{i+k}).
\]
The sum $L_k$ contains $z_i$ once for $i < N-k$ and once for $i \ge k$, whereas $T_k$ contains $z_i$ once for $i < k$
and once for $i \ge N-k$. Thus, $L_k + T_k = 2\sum_i z_i$, so that $2L_k \equiv 2T_k \pmod 4$, which shows the first
congruence. The second one follows from $T_k + T_{N-k} = 2\sum_i z_i$.
\end{proof}

We now give the explicit terms of the trellis certificate~\eqref{eq:trellis}. For an integer $Q \ge 1$ and
$\delta \in \{0, 1\}$, define
\[
\beta(\lambda, \delta, Q) = \begin{cases} 2\max\{\lambda, 0\} + 2\delta\max\{-\lambda, 0\}, & Q + \delta \text{ odd}, \\
2\delta\max\{-\lambda, 0\}, & Q + \delta \text{ even}. \end{cases}
\]
For $1 \le v \le F-1$, $0 \le t \le H-1$, and $p \in \{0, 1\}$, set
\begin{align*}
\rho_v(p) &= -\psi(\lambda_{m+v},\, N - m - v - 2p,\, b_{m+v}) + \beta(\lambda_v,\, p \oplus p_0,\, F - v), \\
\sigma_t(p) &= \begin{cases} \rho_{t+1}(p) + \rho_{F-1-t}(p), & t + 1 \ne F - 1 - t, \\ \rho_{t+1}(p), & t + 1 = F - 1 - t.
\end{cases}
\end{align*}
The minimum in~\eqref{eq:trellis} equals $\min\{V_{H-1}(0), V_{H-1}(1)\}$, where
\[
V_0(p) = w_0(p \oplus p_0) + \sigma_0(p), \qquad V_t(p) = \min_{p' \in \{0,1\}} \bigl\{V_{t-1}(p') + w_t(p \oplus p')\bigr\} +
\sigma_t(p), \quad 1 \le t \le H-1.
\]

\begin{proof}[Proof of Theorem~\ref{thm:trellis}]
Consider a completion $s$ of the node, with the parities $p_t$ and the choices $d_t$ defined by~\eqref{eq:parity}.
We first determine a residue $r_k$ with $C_k \equiv r_k \pmod 4$ for every lag. For $1 \le k \le m$ the lag $N-k$
involves fixed entries only, so $C_{N-k} = c_{N-k}$, and Lemma~\ref{lem:pair} gives $C_k \equiv N - c_{N-k} \pmod 4$. The
remaining lags are $m + v$ with $1 \le v \le F-1$. By Lemma~\ref{lem:chain}, the lags $m + t + 1$ and
$N - (m + t + 1) = m + (F - 1 - t)$ both have the parity $p_{t+1}$, so that
\[
C_{m+v} \equiv N - m - v - 2p_{t+1} \pmod 4 \qquad \text{for } v = t + 1 \text{ and } v = F - 1 - t, \quad 0 \le t \le H-1 .
\]
These values of $v$ cover $1, \ldots, F-1$, and the two values coincide only if $F$ is even and $t = H - 1$.
It follows from~\eqref{eq:psi} and $|C_k| \ge b_k$ that
\begin{equation}\label{eq:lagwise}
E = \sum_{k=1}^{N-1} C_k^2 \ge \sum_{k=1}^{N-1} \lambda_k C_k - \sum_{k=1}^{N-1} \psi(\lambda_k, r_k, b_k).
\end{equation}

We turn to the first sum in~\eqref{eq:lagwise}. Since $C_k = c_k + a_k^T y + q_k(y)$, we have
\begin{equation}\label{eq:split}
\sum_{k=1}^{N-1} \lambda_k C_k = \sum_{k=1}^{N-1} \lambda_k c_k + g^T y + \sum_{k=1}^{N-1} \lambda_k q_k(y).
\end{equation}
The free entries enter $g^T y$ in the pairs $s_{m+t}$, $s_{N-1-m-t}$, $0 \le t \le H-1$, together with the middle
entry $s_{m+H}$ when $F$ is odd. A pair with $s_{m+t} = s_{N-1-m-t}$ contributes $\pm(g_{m+t} + g_{N-1-m-t})$, and a
pair with entries of opposite sign contributes $\pm(g_{m+t} - g_{N-1-m-t})$. Therefore,
\[
g^T y \ge \sum_{t=0}^{H-1} w_t(d_t) - \epsilon\, |g_{m+H}| .
\]
The products of two free entries satisfy $|q_k| \le Q_k$, and hence $\lambda_k q_k \ge -|\lambda_k|\, Q_k$ for every
$k$. For $1 \le v \le F-1$ this bound can be sharpened. The number $q_v$ is the autocorrelation at lag $v$ of the
sequence $s_m, \ldots, s_{N-m-1}$ of length $F$, whose sums of the form $T_j$ are $T_{m+j} - T_m$. Application of
Lemma~\ref{lem:chain} to this sequence shows that
\[
Q_v - q_v \equiv 2(p_{t+1} \oplus p_0) \pmod 4 \qquad \text{for } v = t + 1 \text{ and } v = F - 1 - t,
\]
where $Q_v = F - v$. Let $q$ and $Q$ be integers with $|q| \le Q$ and $Q - q \equiv 2\delta \pmod 4$. Then the
largest possible value of $q$ is $Q - 2\delta$, and the smallest possible value is $-Q$ if $Q + \delta$ is even and
$-Q + 2$ otherwise. Minimizing $\lambda q$ over these values for $\lambda \ge 0$ and for $\lambda < 0$ gives
\[
\lambda q \ge -|\lambda|\, Q + \beta(\lambda, \delta, Q).
\]
We conclude that
\[
\sum_{k=1}^{N-1} \lambda_k q_k \ge -\sum_{k=1}^{N-1} |\lambda_k|\, Q_k + \sum_{v=1}^{F-1} \beta(\lambda_v,\, p_{t(v)+1}
\oplus p_0,\, F - v),
\]
where $t(v) = \min\{v, F - v\} - 1$.

Substituting these bounds and~\eqref{eq:split} into~\eqref{eq:lagwise}, and collecting the terms that depend on
$p_{t+1}$ into $\sigma_t(p_{t+1})$, gives
\begin{align*}
E \ge {} & \sum_{k=1}^{N-1} \bigl(\lambda_k c_k - |\lambda_k|\, Q_k\bigr) - \sum_{k=1}^{m} \bigl(\psi(\lambda_k,
N - c_{N-k}, b_k) + \psi(\lambda_{N-k}, c_{N-k}, b_{N-k})\bigr) \\
& - \epsilon\, |g_{m+H}| + \sum_{t=0}^{H-1} \bigl(w_t(d_t) + \sigma_t(p_{t+1})\bigr).
\end{align*}
The last sum is one of the sums over which the minimum in~\eqref{eq:trellis} is taken. This shows the theorem.
\end{proof}
 
\section*{Declaration of generative AI use}
During this work the author used large language models (Claude, Anthropic) to write and
profile the GPU search code, and to provide typographical proofreading of the manuscript.

The author drafted, edited and reviewed all of the content and takes full responsibility for it.

\bibliographystyle{plainurl}
\bibliography{refs}

\end{document}